\documentclass[11pt]{amsart}
\usepackage[left=3cm,right=3cm,top=3cm,bottom=3cm]{geometry}

\usepackage{enumerate, mathrsfs,color,amssymb}
\usepackage{amsmath,latexsym}
\usepackage[T1]{fontenc}
\usepackage[varg]{pxfonts}
\usepackage[hidelinks]{hyperref}
\usepackage{xcolor}

\usepackage{enumitem}
\usepackage{booktabs}

\newtheorem{theorem}{Theorem}[section]
\newtheorem{proposition}[theorem]{Proposition}
\newtheorem{lemma}[theorem]{Lemma}
\newtheorem{corollary}[theorem]{Corollary}

\theoremstyle{definition}

\newtheorem{example}[theorem]{Example}

\newtheorem{remark}[theorem]{Remark}

\def\M{\mathscr{M}}
\def\N{\mathscr{N}}
\def\A{\mathscr{A}}
\def\B{\mathscr{B}}
\def\H{\mathscr{H}}
\def\S{\mathcal{S}}
\def\U{\mathscr{U}}
\def\P{\mathscr{P}}
\def\R{\mathscr{R}}
\numberwithin{equation}{section}

\definecolor{orcidcolor}{HTML}{A6CE39}

\makeatletter
\@namedef{subjclassname@2020}{\textup{2020} Mathematics Subject Classification}
\makeatother

\usepackage[numbers,sort&compress]{natbib}
\allowdisplaybreaks[4]

\hypersetup{
pdftitle={Unitary Commutators and Four Symmetries in Type II1 Algebras}, pdfauthor={Liguang Wang, Zhenquan Wang, and Yuanhang Zhang} }

\begin{document}

\title[Four Symmetries in Type \texorpdfstring{$\mathrm{II}_1$}{II1}]{Unitary Commutators and Four Symmetries in Type $\mathrm{II}_1$ Algebras}

\author[L. Wang]{Liguang Wang}
\address[L. Wang]{School of Mathematical Sciences, Qufu Normal University, Qufu, Shandong, 273165, China}\email{wangliguang0510@163.com}

\author[Z. Wang]{Zhenquan Wang}
\address[Z. Wang]{School of Mathematical Sciences, Qufu Normal University, Qufu, Shandong, 273165, China}\email{wangzhenquan1997@163.com}

\author[Y. Zhang]{Yuanhang Zhang}
\address[Y. Zhang]{School of Mathematics, Jilin University, Changchun, Jilin, 130012, China}
\email{zhangyuanhang@jlu.edu.cn}

\thanks{ORCID iDs: Liguang Wang, \href{https://orcid.org/0000-0001-6449-7405}{https://orcid.org/0000-0001-6449-7405}; Zhenquan Wang, \href{https://orcid.org/0009-0009-0976-8466}{https://orcid.org/0009-0009-0976-8466};
Yuanhang Zhang, \href{https://orcid.org/0000-0001-7215-7793}{https://orcid.org/0000-0001-7215-7793}}

\begin{abstract}
Every unitary in a type $\mathrm{II}_1$ von Neumann algebra is a commutator of two unitaries. Consequently, every unitary is a product of four symmetries, each interchanging a prescribed reducing pair of equivalent complementary projections, and this answers in the affirmative the questions of Bhat, Nayak, and Shankar. The last symmetry may be prescribed, all four can be chosen with zero center-valued trace, and the bound four is optimal. In a type $\mathrm{II}_1$ factor, a unitary lies in the norm closure of the set of products of two symmetries exactly when its center-valued spectral distribution is invariant under conjugation; in particular, every Haar unitary is such a limit. For a Haar unitary, the four symmetries can be chosen inside the relative commutant exactly when this commutant has no nonzero type I direct summand.
\end{abstract}
\maketitle

\section{Introduction}

For a complex Hilbert space ${\H}$, let ${\B}({\H})$ denote the algebra of all bounded linear operators on ${\H}$. For a finite von Neumann algebra $\mathscr{M}$, let $T_{\mathscr{M}}:\mathscr{M}\to Z(\mathscr{M})$ be its normalized center-valued trace, where $Z(\mathscr{M})$ is the center of $\mathscr{M}$. Two projections $p$ and $q$ in a von Neumann algebra $\mathscr{M}$ are equivalent, denoted by $p\sim q$, if there is a partial isometry $v\in \mathscr{M}$ such that $v^*v=p$ and $vv^*=q$. In a finite von Neumann algebra $\mathscr{M}$, $p\sim q$ if and only if $T_{\mathscr{M}}(p)=T_{\mathscr{M}}(q)$ \cite{Takesaki}.

On a type $\mathrm{II}_1$ factor $\mathscr{M}$ with normalized trace $\tau$, the Fuglede--Kadison determinant of an invertible element $x\in \mathscr{M}$ is $\Delta_\tau(x)=\exp(\tau(\log |x|))$, where $|x|=(x^*x)^{1/2}$ \cite{FugledeKadison}. In particular, $\Delta_\tau(u)=1$ for all $u\in{\U}(\mathscr{M})$.
For a faithful normal tracial state $\tau$ on a type II$_1$ factor $\mathscr{M}$, a unitary $u\in\mathscr{M}$ is Haar with respect to $\tau$ if $\tau(u^n)=0$ for all $n\in\mathbb Z\setminus\{0\}$.

For a von Neumann algebra $\mathscr{M}\subset {\B}({\H}) $ with identity $1$, let
$$
 {\U}(\mathscr{M})=\{u\in \mathscr{M}:u^*u=uu^*=1\}$$ and $$
 {\S}(\mathscr{M})=\{s\in{\U}(\mathscr{M}):s=s^*\}.
$$
The elements of ${\S}(\mathscr{M})$ are called symmetries. For natural numbers $k\ge1$, put
$$
 {\S}(\mathscr{M})^k=\{s_1\cdots s_k:s_1,\ldots,s_k\in{\S}(\mathscr{M})\}.
$$
Since $1\in{\S}(\mathscr{M})$, we have ${\S}(\mathscr{M})^k\subseteq{\S}(\mathscr{M})^{k+1}$. Let ${\P}(\mathscr{M})$ be the set of all projections in $\mathscr{M}$. For $ p\in{\P}(\mathscr{M})$, $p\neq 0$, $p\mathscr{M} p$ is a von Neumann algebra on $p({\H})$ with identity $p$.

Kadison \cite{KadisonInfinite} asked about the algebraic structure of the unitary group of a type $\mathrm{II}_1$ factor. In the same discussion he reported Kakutani's four-symmetry factorization in type $\mathrm I_\infty$ and Halmos's example $e^{2\pi i/3}1\notin{\S}({\B}({\H}))^3$. Halmos and Kakutani \cite{HalmosKakutani} subsequently proved that for any infinite-dimensional complex Hilbert space ${\H}$,
$$
 {\S}({\B}({\H}))^3\subsetneq
 {\S}({\B}({\H}))^4={\U}({\B}({\H})).
$$
Fillmore  \cite{Fillmore} proved ${\S}(\mathscr{M})^4={\U}(\mathscr{M})$ for every properly infinite von Neumann algebra $\mathscr{M}$.  { Hamhalter, Kalenda and Peralta \cite{HKP} also gave some results on products of symmetries in JB$^{\ast}$-algebras. }

Let $M_n(\mathbb C)$ denote the algebra of $n\times n$ complex matrices. Every symmetry in $M_n(\mathbb C)$ has determinant $\pm1$. Radjavi \cite{RadjaviMatrices} proved that
$$
 {\S}(M_n(\mathbb C))^4
 =\{u\in{\U}(M_n(\mathbb C)):\det u\in\{1,-1\}\}.
$$
In the homogeneous type $\mathrm I_n$ case, Bhat, Nayak, and Shankar \cite{BNS} obtained the corresponding criterion with determinant taken over the center. Lim, Lu, and Ye \cite{LimLuYe} considered factorizations of $\operatorname{SU}(n)$ by complex Grassmannians, realized as sets of self-adjoint involutions with prescribed dimensions of their eigenspaces.

{Broise \cite{Broise} showed that every unitary in a type $\mathrm{II}_1$ factor is a product of finitely many symmetries; combined with the properly infinite case discussed below, this shows that a factor $\mathscr{M}$ is not of type $I_n$ ($n$ finite) if and only if every unitary in $\mathscr{M}$ is a product of finitely many symmetries. Fack and de la Harpe \cite{FackHarpe}  described a factorization of every unitary with center-valued trace 0 in a finite von Neumann algebra as a sum of  commutators.} Davis \cite{Davis} and Radjavi and Williams \cite{RadjaviWilliams} showed that a unitary $u$ on a Hilbert space is the product of two symmetries if and only if $u$ is unitarily equivalent to $u^{\ast}$. In a von Neumann algebra $\mathscr{M}$, Bhat, Nayak, and Shankar \cite{BNS} proved
$$
 u\in{\S}(\mathscr{M})^2
 \quad\Longleftrightarrow\quad
 \text{there is } w\in{\U}(\mathscr{M})\text{ such that }wuw^*=u^*.
$$

Marcoux, Radjavi, and Zhang \cite{MarcouxRadjaviZhang} give characterizations for a unitary in $M_n(\mathbb C)$ with exactly two eigenvalues to be the product of three symmetries.

A related factorization problem concerns the unitary orbit of the bilateral shift $B$ on a separable infinite-dimensional Hilbert space. A unitary operator is called a bicycle if it is the product of two operators unitarily equivalent to $B$. Marcoux, Omladi\v{c}, Radjavi, and Zhang \cite{MarcouxOmladicRadjaviZhang} proved that every unitary operator is a product of three such operators, and Aouichaoui \cite{Aou} proved that every unitary operator is a bicycle, answering Question 1 of \cite{MarcouxOmladicRadjaviZhang}.

 In the type $\mathrm{II}_1$ case the factorization of Broise \cite{Broise} was made quantitative by Dowerk and Thom \cite{DowerkThom}, who showed that every unitary in a type $\mathrm{II}_1$ factor is a product of at most sixteen symmetries.
Bhat, Nayak, and Shankar \cite{BNS} proved that ${\S}(\mathscr{M})^6={\U}(\mathscr{M})$ for all type $\mathrm{II}_1$ von Neumann algebras. {They also proved that every finite-spectrum unitary is a product of four symmetries and that products of three symmetries are not norm dense. Consequently,}
$$
 \overline{{\S}(\mathscr{M})^3}^{\,\|\cdot\|}
 \subsetneq\overline{{\S}(\mathscr{M})^4}^{\,\|\cdot\|}
 ={\S}(\mathscr{M})^6={\U}(\mathscr{M})\qquad(\mathscr{M}\ne0)
$$
where $\|\cdot\|$ denotes the operator norm. {Bhat, Nayak, and Shankar \cite{BNS} ask whether ${\S}(\mathscr{M})^4={\U}(\mathscr{M})$ for type $\mathrm{II}_1$ algebras, including the hyperfinite factor and the case $\mathscr{M}\cong M_2(\mathscr{M})$. They also ask whether every Haar unitary in a type $\mathrm{II}_1$ factor $\mathscr{M}$ is a product of four symmetries in $\mathscr{M}$.}

The aim of this paper is to answer these two questions. Theorem~\ref{thm:main} below answers the first question; since it applies to every unitary, it answers the second question as well. Moreover, for a Haar unitary in a type $\mathrm{II}_1$ factor the factor count can be reduced to two at the cost of passing to norm limits (Section~\ref{sec:haar}). The following theorem is our main result in this paper.

\begin{samepage}
\begin{theorem}\label{thm:main}
Let $\mathscr{M}$ be a type $\mathrm{II}_1$ von Neumann algebra and $u\in{\U}(\mathscr{M})$.
\begin{enumerate}[label=\textup{(\roman*)},leftmargin=*]
\item There are a projection $p$ and a symmetry $s_4$ satisfying
$$
 pu=up,\qquad T_{\mathscr{M}}(p)=\tfrac12 1,\qquad s_4ps_4=1-p.
$$
\item For every pair $(p,s_4)$ satisfying the conditions in (i), there exist $s_1,s_2,s_3\in{\S}(\mathscr{M})$ such that
$$
 u=s_1s_2s_3s_4,\qquad
 s_jps_j=1-p,\quad T_{\mathscr{M}}(s_j)=0\qquad(1\le j\le4).
$$
\end{enumerate}
In particular, ${\S}(\mathscr{M})^3\subsetneq{\S}(\mathscr{M})^4={\U}(\mathscr{M})$.
\end{theorem}
\end{samepage}

For a normal operator $x\in \mathscr{M}$, write $\operatorname{sp}(x)$ for its spectrum and $1_D(x)$ for its spectral projection of a Borel set $D$. We use $W^*(x)$ for the unital von Neumann subalgebra of $\mathscr{M}$ generated by $x$, and $\{x\}'\cap \mathscr{M}=\{a\in \mathscr{M}:ax=xa\}$ for the relative commutant of $x$ in $\mathscr{M}$. For unitaries $x,y$ in a von Neumann algebra we write $[x,y]=xyx^*y^*$ for their multiplicative commutator.

For a faithful normal tracial state $\tau$ on $\mathscr{M}$, write
$$
 \|x\|_2=\tau(x^*x)^{1/2},\qquad
 \tau_e=\frac{\tau|_{e\mathscr{M} e}}{\tau(e)}\ (0\ne e\in{\P}(\mathscr{M})),\qquad
 \mu_u(D)=\tau(1_D(u))\ (u\in{\U}(\mathscr{M})).
$$
The completion of $\mathscr{M}$ under the norm $\|\cdot\|_2$ is denoted by $L^2(\mathscr{M},\tau)$. Here $\tau_e$ is the normalized trace on $e \mathscr{M} e$ and $\mu_u$ is the spectral distribution of $u$ with respect to $\tau$.

The paper contains two further main results. First, every unitary in a type $\mathrm{II}_1$ factor is a single multiplicative commutator of two unitaries (Theorem~\ref{thm:commutator}), and, after disintegration over the center, every unitary in a type $\mathrm{II}_1$ von Neumann algebra is a commutator of two unitaries (Proposition~\ref{prop:central}). Second, in a finite von Neumann algebra, a unitary lies in the norm closure of ${\S}(\mathscr{M})^2$ exactly when its center-valued spectral distribution is invariant under conjugation (Theorem~\ref{thm:two-closure}); for Haar unitaries the approximants can be chosen explicitly (Corollary~\ref{cor:haar-approx}), while Theorem~\ref{prop:relative} and Proposition~\ref{prop:noncommuting} determine when the four symmetries of Theorem~\ref{thm:main} can be chosen inside the relative commutant $\{u\}'\cap\mathscr{M}$.

In Section~\ref{sec:commutators} we prove Theorem~\ref{thm:commutator}: every unitary in a type $\mathrm{II}_1$ factor is a single multiplicative commutator of two unitaries. Lemma~\ref{lem:blocks} produces self-adjoint blocks whose partial exponential products are norm-controlled and whose total product has a principal logarithm of norm at most $\varepsilon$ and trace zero; the iteration in Theorem~\ref{prop:fixed-commutator} converts this structure into an exact commutation relation, and the scalar compressions of Wen, Fang, and Yao \cite{WenFangYao} together with roots of unity reduce an arbitrary unitary to this case. Section~\ref{sec:four} removes the factor assumption: Proposition~\ref{prop:central} disintegrates over the center and shows that every unitary in a type $\mathrm{II}_1$ von Neumann algebra is a commutator of two unitaries; combined with the $2\times2$ corner reduction of Lemma~\ref{lem:four-matrix}, this proves Theorem~\ref{thm:main}, and Corollary~\ref{cor:general-four} completes the classification for arbitrary von Neumann algebras using Fillmore's theorem and the type I criterion of \cite{BNS}.

In Section~\ref{sec:haar} we study products of two symmetries. By Sherman's criterion, a unitary lies in the norm closure of ${\S}(\mathscr{M})^2$ exactly when its center-valued spectral distribution is invariant under conjugation (Theorem~\ref{thm:two-closure}), and the approximants may be chosen to share the center-valued spectral distribution of $u$. For Haar unitaries the construction is explicit with a computable rate (Corollary~\ref{cor:haar-approx}), and the last symmetry of Theorem~\ref{thm:main} may be chosen as an explicit corner symmetry (Proposition~\ref{prop:haar-corners}). Theorem~\ref{prop:relative} then characterizes when the four symmetries can be chosen inside the relative commutant $\{u\}'\cap\mathscr{M}$; Proposition~\ref{prop:noncommuting} provides the quantitative obstruction for Haar unitaries, and Example~\ref{ex:singular} exhibits a singular masa with an explicit four-factorization.

\section{Single unitary commutators}\label{sec:commutators}

The goal of this section is Theorem~\ref{thm:commutator}: every unitary in a type $\mathrm{II}_1$ factor is a single multiplicative commutator of two unitaries. For a self-adjoint element with trace zero and nonzero kernel, Lemma~\ref{lem:blocks} builds self-adjoint blocks whose partial exponential products are norm-controlled and whose total product has a principal logarithm of norm at most $\varepsilon$, trace zero, and a nonzero fixed projection; the iteration in Theorem~\ref{prop:fixed-commutator} converts this structure into an exact commutation relation, so that every unitary $v$ with $1_{\{1\}}(v)\ne0$ is a single commutator. The scalar compressions of Wen, Fang, and Yao (Lemmas~\ref{lem:compression} and~\ref{lem:matching}) produce a root of unity as an eigenvalue of a matched product in the atomless case, Corollary~\ref{cor:root} and Lemma~\ref{lem:cyclic-lift} lift this to the unitary itself, and Weyl pairs handle the point spectrum.

\subsection{Unitaries with a nonzero fixed projection}

The following result is our key lemma in this paper.

\begin{lemma}\label{lem:blocks}
Let $\mathscr{N}$ be a type $\mathrm{II}_1$ factor with a normalized faithful trace $\tau$, and let $H=H^*\in \mathscr{N}$ satisfy $\tau(H)=0$ and $1_{\{0\}}(H)\ne0$. Set $L=\|H\|$ and fix $0<\varepsilon<1$. There is a finite or countable family of tuples $(e_1,\ldots,e_m)$, with $m\ge2$ in each tuple, whose entries form an orthogonal partition of $1$ and satisfying
$$
 e_jH=He_j,\qquad \tau(e_j)=\tau(e_1)>0\quad(1\le j\le m).
$$
For each tuple one can choose matrix units identifying the corners $e_j\mathscr{N} e_j$ with $e_1\mathscr{N}e_1$ such that, with $H_j$ the image of $He_j$ and $1_{\mathrm b}=e_1$, the following hold:
\begin{gather}
 \|e^{iH_j}\cdots e^{iH_1}-1_{\mathrm b}\|\le L+\varepsilon
 \quad (1\le j\le m),\label{eq:partial-bound}\\
 R=e^{iH_m}\cdots e^{iH_1},\qquad
 \|\operatorname{Log}R\|\le\varepsilon,\qquad
 \tau(\operatorname{Log}R)=0,\qquad 1_{\{1\}}(R)\ne0 .\label{eq:residual}
\end{gather}
Here $\tau$ is restricted to the first corner and $\operatorname{Log}$ denotes the principal operator logarithm.
\end{lemma}

\begin{proof}
When $H=0$, it suffices to partition $1$ into two equivalent projections. In the following we assume that $H\ne0$. Choose a maximal abelian von Neumann subalgebra $\mathscr{A}$ of $\mathscr{N}$ containing $H$. The algebra $\mathscr{A}$ is diffuse. Indeed, suppose that $\mathscr{A}$ has a minimal projection $e$. Then $e\mathscr{A}e=\mathbb Ce$, so $e\mathscr{N}e$ commutes with $\mathscr{A}$; but $e\mathscr{N}e$, being a corner of the factor $\mathscr{N}$, is of type $\mathrm{II}_1$, which is impossible for an abelian algebra.

Let $P_+=1_{(0, +\infty)}(H)$, $P_-=1_{(-\infty, 0)}(H)$, $P_0=1_{\{0\}}(H)$ be the positive, negative and zero spectral projections of $H$, respectively. Let $$
 \rho=\frac{\tau(P_0)}{\tau(P_++P_-)}>0.
$$
Define finite measures on the projections of $\mathscr{A} P_+$ and $\mathscr{A} P_-$ by
$$
 \mu_+(P)=\tau(HP),\qquad \mu_-(Q)=-\tau(HQ)
$$
respectively.
The measures $\mu_+$ and $\mu_-$ are atomless since $\mathscr{A} P_+$ and $\mathscr{A} P_-$ are also diffuse.
In particular,
$$
 \{\mu_\pm(F):F\in{\P}(\mathscr{A}),\ F\le E\}
 =[0,\mu_\pm(E)]\qquad(E\in{\P}(\mathscr{A}),\ E\le P_\pm).
$$

Finally we have $\mu_+(P_+)=\mu_-(P_-)$ since $\tau(H)=0$.

Fix any $a,b\in(0,L]$ with $a/b$ irrational. Let $\delta=\min\{a,b,\varepsilon/4\}$. We can choose positive integers $k_-,\ell_-,k_+,\ell_+$ such that
\begin{equation}\label{eq:integer-ratios}
 -\delta<k_-a-\ell_-b<0<k_+a-\ell_+b<\delta.
\end{equation}
They can be chosen so that, with $n_\pm=k_\pm+\ell_\pm$ and $m=\max\{n_-, n_+\}$,
\begin{equation}\label{eq:length-budget}
 m\le (1+\rho/2)n_\pm .
\end{equation}
Put $\beta=b/(a+b)$ and choose $0<\eta<\min(a,b,\varepsilon/4)/(a+b)$. Set $J_-=(0,\eta)$ and $J_+=(1-\eta,1)$ in $\mathbb R/\mathbb Z$. Density of the irrational rotation and compactness of $ R/\mathbb Z$ give an integer $K$ such that
$$
 \bigcup_{j=0}^K(J_\sigma-j\beta)=\mathbb R/\mathbb Z
 \qquad(\sigma=\pm).
$$
Take $N_0\in\mathbb N$ large with $K/N_0\le\rho/2$ and choose $n_\sigma\in[N_0,N_0+K]\cap\mathbb N$ with $\{n_\sigma\beta\}\in J_\sigma$ (for $\sigma=+$ or $-$). Then
$$
 k_-=\lfloor n_-\beta\rfloor,\quad k_+=\lceil n_+\beta\rceil,\quad
 \ell_\sigma=n_\sigma-k_\sigma,\quad
 k_\sigma a-\ell_\sigma b=(a+b)(k_\sigma-n_\sigma\beta).
$$
These integers are positive for large $N_0$. The last expression has the required sign and modulus less than $\min(a,b,\varepsilon/4)$. Also $m/n_\sigma\le1+K/N_0$.

Choose a relatively open rectangle about $(a,b)$ in $(0,L]^2$ such that the two strict signs in \eqref{eq:integer-ratios} persist on its relative closure and each coordinate differs from the corresponding coordinate of $(a,b)$ by at most $\varepsilon/(4m)$. The two conditions serve different purposes below: the persistence of the signs locates the quotients $p_0/q_0$ of the cut projections between $k_-/l_-$ and $k_+/l_+$ (through the averages $a',b'$, which lie in the closure of the rectangle), whereas the bound $\varepsilon/(4m)$ controls the deviation of the spectral values of $H$ on the rectangle from the constants $a$ and $-b$ attached to the entries. The subspace of pairs with irrational ratio is second countable, so a countable subfamily covers that subspace. For Borel sets $I,J\subseteq(0,L]$, let
$$
 P(I)=1_I(H),\qquad Q(J)=1_J(-H),\qquad
 \nu_+(I)=\mu_+(P(I)),\quad \nu_-(J)=\mu_-(Q(J)).
$$
Each finite measure $\nu_\pm$ has at most countably many atoms. For $r\in\mathbb Q_{>0}$, the product mass of the graph $\{(a,b):a=rb\}$ is
$$
 \int \nu_+(\{rb\})\,d\nu_-(b)
 =\sum_{\substack{a\in(0,L]\\\nu_+(\{a\})>0}}
       \nu_+(\{a\})\,\nu_-(\{a/r\}).
$$
Thus the mass on rational-ratio graphs is carried by pairs of atoms. For each such pair, add the rectangle $\{a\}\times\{b\}$ and choose positive integers $k,l$ with $ka=lb$. The resulting countable family covers full $\nu_+\otimes\nu_-$-measure.

Enumerate the rectangles as $I_n\times J_n$. Starting with $U_0=P_+$ and $V_0=P_-$, set
$$
 A_n=U_{n-1}P(I_n),\qquad B_n=V_{n-1}Q(J_n),\qquad
 t_n=\min\{\mu_+(A_n),\mu_-(B_n)\}.
$$
Choose $P_n\le A_n$ and $Q_n\le B_n$ in $\mathscr{A}$ with $\mu_+(P_n)=\mu_-(Q_n)=t_n$. Take $P_n=A_n$ if the minimum is attained on the positive side and $Q_n=B_n$ if it is attained on the negative side. With $U_n=U_{n-1}-P_n$ and $V_n=V_{n-1}-Q_n$, we have
\begin{equation}\label{eq:trace-balance}
 \tau(HP_n)+\tau(HQ_n)=0.
\end{equation}
Let $U_\infty=\bigwedge_n U_n$ and $V_\infty=\bigwedge_n V_n$. Normality gives
$$
 \mu_+(U_\infty)
 =\mu_+(P_+)-\sum_n t_n
 =\mu_-(P_-)-\sum_n t_n
 =\mu_-(V_\infty).
$$ Define the remaining amplitude measures by $\nu_{+,\infty}(I)=\mu_+(U_\infty P(I))$ and $\nu_{-,\infty}(J)=\mu_-(V_\infty Q(J))$. They are dominated by $\nu_+,\nu_-$. Their product vanishes on each $I_n\times J_n$, because one side was exhausted at step $n$. Since $\nu_{+,\infty}\otimes\nu_{-,\infty}
\le\nu_+\otimes\nu_-$ and the rectangles cover a set of full
$\nu_+\otimes\nu_-$ measure,
$$
 \mu_+(U_\infty)\mu_-(V_\infty)
 =\sum_{n} (\nu_{+,\infty}\otimes\nu_{-,\infty})(C_n)=0,
 \qquad
 C_n=(I_n\times J_n)\setminus\bigcup_{i<n}(I_i\times J_i).
$$
The two masses are equal, so faithfulness yields $U_\infty=V_\infty=0$. For a finite list use the residuals after the last step in place of the infima. Discarding the steps with $t_n=0$ leaves an orthogonal partition of $P_++P_-$.

Fix one pair $P=P_n,Q=Q_n$ of positive mass. Set
$$
 p_0=\tau(P),\quad q_0=\tau(Q),\quad
 a'=\frac{\tau(HP)}{p_0},\quad b'=-\frac{\tau(HQ)}{q_0}.
$$ These averages belong to the closure of the chosen rectangle. For a rectangle centered at an irrational-ratio pair, \eqref{eq:trace-balance} and the two strict signs give
$$
 \frac{k_-}{\ell_-}<\frac{b'}{a'}=\frac{p_0}{q_0}
 <\frac{k_+}{\ell_+}.
$$
Set $r_\sigma=k_\sigma/\ell_\sigma$, $\sigma\in\{-,+\}$, and
$$
 \theta=\frac{r_+-p_0/q_0}{r_+-r_-},\qquad
 c_-=\frac{\theta q_0}{\ell_-},\quad c_+=\frac{(1-\theta)q_0}{\ell_+}.
$$
Then $0<\theta<1$ and
$(p_0,q_0)=\sum_{\sigma=\pm}c_\sigma(k_\sigma,\ell_\sigma)$.
For each $\sigma$, cut $k_\sigma$ projections from $P$ and $\ell_\sigma$ from $Q$, all of trace $c_\sigma$. In the singleton case use one list with $m=k+\ell$ and equal trace $p_0/k=q_0/\ell$. Write $\Sigma$ for the index set of the lists. In both cases denote the common trace of the entries in list $\sigma$ by $c_\sigma$ and its number of nonzero scalar entries by $n_\sigma=k_\sigma+\ell_\sigma$.

Choose orthogonal $G_n\le P_0$ in $\mathscr{A}$ for the pairs of positive mass, with
$$
 \tau(G_n)=\rho\bigl(\tau(P_n)+\tau(Q_n)\bigr),\qquad
 \sum_n\tau(G_n)=\tau(P_0).
$$
Diffuseness permits the successive cuts, and faithfulness gives $\sum_nG_n=P_0$. For the current pair, adjoin $m-n_\sigma$ projections of trace $c_\sigma$ from $G_n$ to list $\sigma$. The trace used is
$$
 d_n=\sum_{\sigma\in\Sigma}(m-n_\sigma)c_\sigma
 \le\frac{\rho}{2}(p_0+q_0)
$$
by \eqref{eq:length-budget}, with $d_n=0$ in the singleton case. Divide the remaining part of $G_n$ into projections $g_1,\ldots,g_m$ in $\mathscr{A}$, each of trace $(\rho(p_0+q_0)-d_n)/m>0$.

Assign the scalars $a,-b,0$ to the entries taken from $P,Q,G_n$, respectively. In each list, order the nonzero entries by taking a scalar of sign opposite to the current partial sum while both signs remain. At a zero partial sum either sign is allowed. Append the remaining entries, followed by the zeros. If $c_{\sigma,j}$ is the resulting scalar in position $j$, then
$$
 s_{\sigma,j}:=\sum_{i=1}^j c_{\sigma,i}\in[-L,L],\qquad
 |s_{\sigma,m}|=|k_\sigma a-\ell_\sigma b|\le\varepsilon/4.
$$
Indeed, adding an opposite-signed term of modulus at most $L$ preserves $[-L,L]$. Once one sign is exhausted, the sums are monotone up to the final sum, which also belongs to $[-L,L]$ by the choice of $k_\sigma,\ell_\sigma$.

Let $e_{\sigma,j}$ be the projection in position $j$ of list $\sigma$. Put
$$
 e_j=g_j+\sum_{\sigma\in\Sigma} e_{\sigma,j},\qquad
 \tau(e_j)=\tau(g_1)+\sum_{\sigma\in\Sigma}c_\sigma.
$$
Choose partial isometries $v_{0,j}$ from $g_1$ to $g_j$ and $v_{\sigma,j}$ from $e_{\sigma,1}$ to $e_{\sigma,j}$. Then
$$
 v_j=v_{0,j}+\sum_{\sigma\in\Sigma}v_{\sigma,j},\qquad
 H_j=v_j^*Hv_j,\qquad
 v_j^*v_j=e_1,\quad v_jv_j^*=e_j,
$$
with $v_1=e_1$. In $e_1\mathscr{N}e_1$, each $H_j$ commutes with $e_{\sigma,1}$ and $g_1$. The spectral intervals give
$$
 \|(H_j-c_{\sigma,j}e_1)e_{\sigma,1}\|\le\frac{\varepsilon}{4m},
 \qquad H_jg_1=0.
$$
For $R_j(t)=e^{itH_j}\cdots e^{itH_1}$ and $0\le t\le1$, functional calculus and telescoping give
$$
 \|(R_j(t)-e^{it s_{\sigma,j}}e_1)e_{\sigma,1}\|
 \le t\sum_{i=1}^j\|(H_i-c_{\sigma,i}e_1)e_{\sigma,1}\|
 \le\frac{tj\varepsilon}{4m}.
$$
Since $R_j(t)g_1=g_1$ and $|e^{ix}-1|\le |x|$ for $x\in\mathbb R$,
$$
 \|R_j(1)-e_1\|\le L+\varepsilon/4,\qquad
 \|R(t)-e_1\|\le\varepsilon/2,\qquad R(t)=R_m(t).
$$
Thus the power series for $\operatorname{Log}R(t)$ converges on this path. In particular, $\|\operatorname{Log}R(1)\|\le-\log(1-\varepsilon/2)\le\varepsilon$. By cyclicity of the trace, differentiating the series gives
$$
 \frac{d}{dt}\tau(\operatorname{Log}R(t))
 =\tau(R'(t)R(t)^*)=i\sum_{j=1}^m\tau(H_j)=0.
$$
The first equality follows by termwise differentiation under the trace, using $\sup_t\|R(t)-e_1\|<1$ and traciality \cite{HarpeSkandalis}. For the last equality, $\sum_j\tau(H_j)=\tau(H(P+Q+G_n))=0$ by \eqref{eq:trace-balance} and $HG_n=0$. Since $R(0)=e_1$ and $R(1)g_1=g_1$, we have $\tau(\operatorname{Log}R(1))=0$ and $1_{\{1\}}(R(1))\ge g_1\ne0$.
\end{proof}

For one tuple $(e_1, e_2, \cdots, e_m)$ as in Lemma~\ref{lem:blocks}, put $p_{\mathrm{block}}=\sum_{j=1}^{m} e_j$. With the chosen matrix units $E_{jk}=v_jv_k^*$, define
$$
 S=\sum_{j=1}^m E_{j+1,j},\qquad E_{m+1,m}=E_{1m},\qquad S^m=p_{\mathrm{block}}.
$$
In this block put
$$
 Z_1=1_{\mathrm b},\qquad
 Z_j=e^{iH_{j-1}}\cdots e^{iH_1}\quad(2\le j\le m),\qquad
 Z=\operatorname{diag}(Z_1,\ldots,Z_m).
$$
In these coordinates,
$$
 S e^{iH} Z S^*
 =\operatorname{diag}(e^{iH_m}Z_m,e^{iH_1}Z_1,\ldots,
                        e^{iH_{m-1}}Z_{m-1})
 =\operatorname{diag}(R,Z_2,\ldots,Z_m).
$$
Take orthogonal direct sums over the tuples and let $F$ be the sum of their first projections. Denote by $R$ the sum of the corresponding products in $F\mathscr{N}F$. Then
\begin{equation}\label{eq:cyclic-reduction}
 S e^{iH} Z S^*=Z(1-F)+R,\qquad
 ZF=F,\qquad
 \tau(F)\le\tfrac12,\qquad
 \|Z-1\|\le \|H\|+\varepsilon .
\end{equation}
For each block residual $R_{\mathrm{block}}$, the principal logarithm is skew-adjoint. Its self-adjoint argument
$$
 H_{\mathrm{new}}=-i\operatorname{Log}R_{\mathrm{block}}
$$
satisfies $e^{iH_{\mathrm{new}}}=R_{\mathrm{block}}$, $\|H_{\mathrm{new}}\|\le\varepsilon$, $\tau(H_{\mathrm{new}})=0$, and $H_{\mathrm{new}}g_1=0$ for the nonzero projection $g_1$ in the first corner. In the case $H=0$ one may take $g_1=e_1$.

\begin{theorem}\label{prop:fixed-commutator}
Let $v$ be a unitary in a type $\mathrm{II}_1$ factor $\mathscr{N}$. If $1_{\{1\}}(v)\ne0$, then there exist $X,Y\in{\U}(\mathscr{N})$ such that $v=[Y, X]=YXY^{\ast}X^{\ast}$.
\end{theorem}

\begin{proof}
Put $e=1_{\{1\}}(v)$ and let $H_0=\operatorname{Arg}(v)$ be given by the Borel functional calculus, with arguments in $(-\pi,\pi]$. Then $e^{iH_0}=v$, $H_0e=0$, and $\|H_0\|\le\pi$. If $\tau(H_0)=0$, put $H=H_0$. Otherwise choose $k\in\mathbb Z$ and $g\in{\P}(e\mathscr{N} e)$ with
$$
 0<\tau(g)=-\frac{\tau(H_0)}{2\pi k}<\tau(e),\qquad H=H_0+2\pi k g .
$$
The trace bound holds for an integer of sufficiently large modulus and sign opposite to $\tau(H_0)$. Since $H_0g=0$, the correction leaves the exponential unchanged. In both cases
$$
 e^{iH}=v,\qquad \tau(H)=0,\qquad 1_{\{0\}}(H)\ne0,
$$
where in the second case $e-g$ is a nonzero subprojection of $1_{\{0\}}(H)$.

We construct unitaries $X_n,Y_n$, projections $E_n$ and unitaries $R_n$ of $E_n\mathscr{N} E_n$ with
\begin{equation}\label{eq:iteration}
 Y_nX_nY_n^*=vX_n(1-E_n)+R_n,\qquad
 vX_nE_n=E_n .
\end{equation}
At stage $n$, partition $1$ into finite cycles of projections under $P\mapsto Y_n P Y_n^*$. For the set $\mathcal P_n$ of first projections, write $h(P)$ for the cycle length and require
$$
 Y_n^{h(P)}P=P,\quad E_n=\sum_{P\in\mathcal P_n} P,\quad
 R_n=\sum_{P\in\mathcal P_n}e^{iH_{n,P}},\qquad H_{n,P}=H_{n,P}^*\in P\mathscr{N} P.
$$
The exponentials and spectral projections here are taken in $P\mathscr{N}P$. Require
$$
 \tau(H_{n,P})=0,\quad 1_{\{0\}}(H_{n,P})\ne0,\quad
 \|H_{n,P}\|\le L_n,\qquad L_0=\|H\|,\quad L_n=2^{-n}\ (n\ge1).
$$
Start with $(X_0,Y_0,E_0,R_0)=(v^*,1,1,v^*)$, $\mathcal P_0=\{1\}$ and $H_{0,1}=-H$.

Suppose the data at stage $n$ have been constructed. For each first projection $P$, apply \eqref{eq:cyclic-reduction} in $P\mathscr{N} P$ with normalized trace $\tau_P$ to the chosen self-adjoint argument $H_{n,P}$ of its residual. Use $\varepsilon_n=2^{-n-1}=L_{n+1}$. Write $S_P,Z_P,F_P$ for the resulting data. In the old cycle with first projection $P$ and length $h$, transport $Z_P$ to the other projections of the cycle by setting
$$
 \widetilde Z=\sum_P\sum_{r=0}^{h(P)-1}Y_n^r Z_P Y_n^{-r},
$$
where $h(P)$ is the length of the cycle beginning at $P$. This sum is a unitary. Conjugation by $Y_n$ permutes the summands. In particular, $Y_n^{h(P)}Z_PY_n^{-h(P)}=Z_P$ because $Z_P\in P\mathscr{N} P$ and $Y_n^{h(P)}P=P$. Set
$$
 S=1-E_n+\sum_P S_P,\qquad
 X_{n+1}=X_n\widetilde Z,\qquad
 Y_{n+1}=SY_n,\qquad E_{n+1}=\sum_P F_P .
$$
Here $S$ is unitary, being the identity on $1-E_n$ together with the unitaries $S_P$ on the orthogonal corners $P\mathscr{N}P$. The sums are strong operator sums on orthogonal projections. The new residual $R_{n+1}$ is the sum of the residuals supplied by \eqref{eq:cyclic-reduction}.

Write $Z=\widetilde Z E_n=\sum_P Z_P$. By \eqref{eq:iteration}, $vX_n$ reduces $E_n$ and is the identity on that projection. Since $\widetilde Z$ also reduces $E_n$ and $S$ is the identity on $1-E_n$, we obtain
\begin{align*}
 Y_{n+1}X_{n+1}Y_{n+1}^*
 &=S\bigl(vX_n(1-E_n)+R_n\bigr)\widetilde ZS^*\\
 &=vX_{n+1}(1-E_n)+Z(E_n-E_{n+1})+R_{n+1}.
\end{align*}
Also $vX_{n+1}E_n=Z$ and $ZE_{n+1}=E_{n+1}$. {Since $E_{n+1}\le E_n$, these identities give
\begin{align*}
 vX_{n+1}(1-E_n)+Z(E_n-E_{n+1})
 &=vX_{n+1}\bigl((1-E_n)+(E_n-E_{n+1})\bigr)\\
 &=vX_{n+1}(1-E_{n+1}),
\end{align*}
and $vX_{n+1}E_{n+1}=ZE_{n+1}=E_{n+1}$.} Thus both identities in \eqref{eq:iteration} hold at the next stage. If $Q\le P$ is a first layer of a new cycle of length $m$ for $S_P$, its successive layers for $Y_{n+1}$ are the projections
$$
 Y_n^r S_P^j Q(S_P^*)^j(Y_n^*)^r,
 \qquad 0\le j<m,\quad 0\le r<h,
$$
in the order of increasing $r$ for each $j$. For $\xi\in P{\H}$ in a faithful representation of $\mathscr{N}$, the first $h-1$ steps of $Y_{n+1}=SY_n$ act as $Y_n$. At step $h$, the vector returns to $P{\H}$ and $S$ acts there as $S_P$. Thus
$$
 Y_{n+1}^h P=S_PY_n^hP=S_P,\qquad
 Y_{n+1}^{hm}Q=S_P^mQ=Q .
$$ Here the products are operator products, and the last equality of the first identity uses $Y_n^hP=P$; conjugating the equality by powers of $Y_{n+1}$ gives exact return on the entire new cycle. These cycles partition the old cycle because the new cycles in $P$ partition $P$. The first projections of the new cycles sum to $E_{n+1}$, and their residual blocks satisfy \eqref{eq:residual} with norm bound $L_{n+1}$.

The inequality $\tau_P(F_P)\le1/2$ gives $\tau(F_P)\le\tau(P)/2$. Summing over the first projections yields $\tau(E_{n+1})\le\tau(E_n)/2$. Since $S-1$ is supported by $E_n$,
$$
 \|Y_{n+1}-Y_n\|_2\le 2\sqrt{\tau(E_n)}\le 2^{1-n/2}.
$$
The norm estimate in \eqref{eq:cyclic-reduction} gives
$$
 \|X_{n+1}-X_n\|=\|\widetilde Z-1\|\le L_n+\varepsilon_n.
$$
The bounds are summable. Thus $X_n\to X$ in norm for some $X\in{\U}(\mathscr{N})$, and $Y_n$ is Cauchy in $L^2(\mathscr{N},\tau)$. An ultraweak cluster point $Y$ belongs to the unit ball of $\mathscr{N}$. Testing against $\tau(z^*\,\cdot)$ for $z\in \mathscr{N}$ identifies $Y$ with the $L^2$ limit. The adjoint is an isometry for $\|\cdot\|_2$, and for $a,b,c,d\in \mathscr{N}$,
$$
 \|ab-cd\|_2\le\|a\|\,\|b-d\|_2+\|a-c\|_2\,\|d\|.
$$
Consequently $Y^*Y=YY^*=1$ and $Y_nX_nY_n^*\to YXY^*$ in $L^2(\mathscr{N},\tau)$. Since $vX_n\to vX$ in norm and
$$
 \|Y_nX_nY_n^*-vX_n\|_2=\|R_n-E_n\|_2\le2\sqrt{\tau(E_n)}
 \longrightarrow0 ,
$$
we get $YXY^*=vX$ and hence $v=[Y,X]$.
\end{proof}

{ We compare the results of this section with the literature. In \cite{WenFangYao}, the authors show that an element $A$ in a type II$_1$ factor $(\M,\tau)$ with trace $\tau(A)=0$ is a single additive commutator $XY-YX$. Broise \cite{Broise} proved that every unitary in a type II$_1$ factor is a product of finitely many symmetries, and Fack and de la Harpe \cite{FackHarpe} proved that every trace-zero element is a sum of commutators; Kadison \cite{KadisonInfinite} studied the normal subgroup structure of the unitary group of a factor. The results of this section concern the multiplicative single-commutator form $[x,y]=xyx^{\ast}y^{\ast}$; this is the form needed in the corner reduction of Section~\ref{sec:four}, and it parallels the additive single-commutator theorem of \cite{WenFangYao}.}

\subsection{Roots of unity and scalar compressions}

\begin{lemma}\label{lem:cyclic-lift}
Let $a_1,\ldots,a_m$ be unitaries in a unital von Neumann algebra $\mathscr{B}$. If $a_1\cdots a_m=[x,y]$ in ${\U}(\mathscr{B})$, then $\operatorname{diag}(a_1,\ldots,a_m)$ is a single unitary commutator in $M_m(\mathscr{B})$.
\end{lemma}

\begin{proof}
The case $m=1$ is immediate. For $m\ge2$, let $X$ be block diagonal with entries
$$
 X_j=a_{j+1}\cdots a_m y \quad (1\le j<m),\qquad X_m=y .
$$
Let $Y$ send layer $j$ to layer $j+1$ by the identity for $j<m$, and send layer $m$ to layer $1$ by $x$. The first diagonal entry of $[Y,X]$ is $[x,y](a_2\cdots a_m)^*=a_1$. Its $j$-th entry for $j>1$ is $X_{j-1}X_j^*=a_j$.
\end{proof}

\begin{corollary}\label{cor:root}
Let $v\in{\U}(\mathscr{N})$, where $\mathscr{N}$ is a type $\mathrm{II}_1$ factor. If $1_{\{\zeta\}}(v)\ne0$ for a root of unity $\zeta$, then $v$ is a single unitary commutator in $\mathscr{N}$.
\end{corollary}

\begin{proof}
Put $f=1_{\{\zeta\}}(v)$. There exists an integer $m$ such that $\zeta^m=1$. A maximal abelian {von Neumann} subalgebra $\mathscr{A}$ of $\mathscr{N}$ containing $v$ is diffuse, so it admits orthogonal decompositions
$$
 f=\sum_{j=1}^m f_j,\quad 1-f=\sum_{j=1}^m g_j,\qquad
 \tau(f_j)=\tau(f)/m,\quad \tau(g_j)=\tau(1-f)/m .
$$
The projections $e_j=f_j+g_j$ are equivalent and reduce $v$. Choose matrix units identifying $f_j$ with $f_1$ and $g_j$ with $g_1$ in the first corner. In these coordinates,
$$
 v=\operatorname{diag}(a_1,\ldots,a_m),\qquad
 a_jf_1=\zeta f_1,\qquad (a_1\cdots a_m)f_1=f_1\ne0.
$$
Apply Theorem~\ref{prop:fixed-commutator} to $a_1\cdots a_m$ and then Lemma~\ref{lem:cyclic-lift} to $v$.
\end{proof}

\begin{lemma}\label{lem:compression}
Let $u$ be a unitary in a type $\mathrm{II}_1$ factor $\mathscr{N}$. For each $\alpha\in\operatorname{int}\operatorname{conv}\operatorname{sp}(u)$, there is a nonzero projection $e\in \mathscr{N}$ with $eue=\alpha e$. The interior is taken in $\mathbb C$.
\end{lemma}

\begin{proof}
Choose distinct spectral points $z_1,\ldots,z_k$ whose convex hull contains a disk centered at $\alpha$ of radius $r>0$. Indeed, the vertices of a small square centered at $\alpha$ in $\operatorname{conv}\operatorname{sp}(u)$ are each convex combinations of at most three spectral points by Carath\'eodory's theorem. Choose disjoint open arcs $D_j$ about $z_j$ with $\sup_{z\in D_j}|z-z_j|<r/2$. Let $h_j=1_{D_j}(u)$, which is nonzero because $z_j$ is in the spectrum. For $\mu_j=\tau_{h_j}(uh_j)$,
$$
 |\mu_j-z_j|
 \le \|(u-z_j1)h_j\|\le\sup_{z\in D_j}|z-z_j|<r/2.
$$
For every $\xi\in\mathbb T$,
$$
 \max_j\operatorname{Re}(\overline\xi(\mu_j-\alpha))
 \ge \max_j\operatorname{Re}(\overline\xi(z_j-\alpha))
      -\max_j|\mu_j-z_j|>r/2.
$$
The separating hyperplane theorem gives $\alpha\in\operatorname{conv}\{\mu_j\}$.

The theorem of \cite{WenFangYao} states that for finitely many elements of a type $\mathrm{II}_1$ factor there is a decomposition of the identity into nonzero projections $E$ with $EXE=\tau(X)E$ for all of them. Applied to the single element $uh_j\in h_j\mathscr{N}h_j$ with the normalized trace $\tau_{h_j}$, it gives a nonzero projection $f_j\le h_j$ with $f_juf_j=\mu_j f_j$. Cut the $f_j$ to equal positive trace. Choose
$$
 \alpha=\sum_j t_j\mu_j,\quad t_j\ge0,\quad \sum_jt_j=1,\qquad
 v_j^*v_j=f_1,\quad v_jv_j^*=f_j.
$$
Since the $h_j$ are orthogonal and reduce $u$, $v_i^* u v_j=0$ for $i\ne j$. Therefore
$$
 V=\sum_j\sqrt{t_j}\,v_j,\qquad
 V^*V=f_1,\qquad V^* uV=\alpha f_1,\qquad
 e=VV^*,\quad eu e=\alpha e.
\eqno\hbox{\qedsymbol}
$$\let\qed\relax
\end{proof}

\begin{lemma}\label{lem:matching}
Let $p,q$ be nonzero equivalent orthogonal projections in a type $\mathrm{II}_1$ factor $\mathscr{N} $. Suppose $a\in{\U}(p\mathscr{N}  p)$ and $b_0\in{\U}(q\mathscr{N} q)$ each have at least three spectral points in their corners. There is a partial isometry $w$ with $w^*w=p$ and $ww^*=q$ such that $aw^*b_0w$ has a root of unity as an eigenvalue in $p\mathscr{N} p$.
\end{lemma}

\begin{proof}
Write $K_1=\operatorname{conv}\operatorname{sp}_{p\mathscr{N}p}(a^*)$ and $K_2=\operatorname{conv}\operatorname{sp}_{q\mathscr{N}q}(b_0)$. Each hull has nonempty interior since three distinct points of $\mathbb T$ are noncollinear. For $j=1,2$, choose $\beta_j\in\operatorname{int}K_j$ and $\eta_j\in K_j\cap\mathbb T$. The segment $[\beta_j,\eta_j)$ lies in $\operatorname{int}K_j$. By continuity of the modulus, any $r$ with $\max_j|\beta_j|<r<1$ is attained at some $z_j\in[\beta_j,\eta_j)$ for both $j$. For a root of unity $\lambda$ sufficiently close to $z_1/z_2$,
$$
 \alpha=\lambda z_2\in\operatorname{int}K_1\cap\lambda\operatorname{int}K_2.
$$

Set $A=a^*$ and $B=\lambda b_0$. By Lemma~\ref{lem:compression} there are nonzero projections $e\le p$ and $f\le q$ with $eAe=\alpha e$ and $fBf=\alpha f$. Shrink them to the same positive trace. Set $d=(1-|\alpha|^2)^{1/2}$, which is positive, and put
$$
 r_A=d^{-1}(A-\alpha p)e,\qquad
 r_B=d^{-1}(B-\alpha q)f.
$$
The compression identities give $er_A=0$ and $fr_B=0$. Using $eAe=\alpha e$ and $A^*A=p$ gives
$$
 d^2r_A^*r_A
 = e-\alpha eA^*e-\overline\alpha eAe+|\alpha|^2e=d^2e.
$$
Likewise $r_B^*r_B=f$. The complementary projections $p-e-r_Ar_A^*$ and $q-f-r_Br_B^*$ have equal trace since
$$
 \tau(p)-2\tau(e)=\tau(q)-2\tau(f).
$$ Let $t$ be a partial isometry from $e$ to $f$ and $t_0$ a partial isometry between those complementary projections, taking $t_0=0$ if they are zero. Then
$$
 w=t+r_Btr_A^*+t_0
$$
satisfies $w^*w=p$ and $ww^*=q$. The three summands have pairwise orthogonal initial projections summing to $p$ and pairwise orthogonal final projections summing to $q$. As $we=t$ and $wr_A=r_Bt$, we obtain
$$
 wAe=\alpha t+d\,r_Bt=Bwe.
$$
Since $A=a^*$ and $B=\lambda b_0$, multiplication by $aw^*$ gives $(aw^*b_0w)e=\lambda^{-1}e$, with $e\ne0$.
\end{proof}

\begin{theorem}\label{thm:commutator}
Every unitary $u$ in a type $\mathrm{II}_1$ factor $\mathscr{N}$ is a single multiplicative commutator of two unitaries in $\mathscr{N}$.
\end{theorem}

\begin{proof} We first consider the case when $u\in{\U}(\mathscr{N})$ has  atomless spectral distribution. A diffuse maximal abelian von Neumann subalgebra $\A$ of $\N$ containing $u$ gives, by Kadison's diagonalization theorem \cite{KadisonDiagonal},
$$
 pu=up,\quad \tau(p)=1/2,\quad q=1-p,\quad
 p1_{\{z\}}(u)=q1_{\{z\}}(u)=0\qquad(z\in\mathbb T).
$$
Thus the spectra of $a=up$ and $b_0=uq$ in their respective corners are infinite: a point eigenvalue $\lambda$ of $up$ in $p\mathscr{N}p$ would make $1_{\{\lambda\}}(u)p$ nonzero, contrary to the displayed identities, and a unitary with finite spectrum has only point spectrum. Lemma~\ref{lem:matching} gives $w$ with $w^*w=p$, $ww^*=q$, such that $ab$ has a root of unity as an eigenvalue, where $b=w^*b_0w$. By Corollary~\ref{cor:root}, $ab$ is a single unitary commutator in $p\mathscr{N} p$. In the matrix coordinates induced by $w$, apply Lemma~\ref{lem:cyclic-lift} to $\operatorname{diag}(a,b)$.

Now we consider the general case. Let
 $u\in{\U}(\mathscr{N})$ be a unitary. The nonzero point spectral projections $(e_j)_{j\ge1}$ of $u$ form a finite or countable family, since they are pairwise orthogonal and have positive trace. Set $e_0=1-\sum_{j\ge1}e_j$. If $e_0\ne0$, apply the atomless case to $ue_0$ with the trace $\tau_{e_0}$. On each remaining corner, $ue_j=\lambda_j e_j$ for some $\lambda_j\in\mathbb T$.

For a scalar corner, the Weyl pairs used in the scalar construction of Bhat, Nayak, and Shankar \cite{BNS} provide unitaries $x_j,y_j$ with
$$
 x_jy_j=\lambda_jy_jx_j,\qquad [x_j,y_j]=\lambda_j e_j.
$$
For finite order the pair is taken in a unital copy of $M_m(\mathbb C)$ in the corner, where $m$ is the order; for infinite order it comes from the irrational rotation algebra in a unital copy of the hyperfinite type $\mathrm{II}_1$ factor. Thus $[x_j,y_j]=ue_j$ on every nonzero corner, with $j=0$ included if $e_0\ne0$. The orthogonal sums converge in the strong operator topology and give $x,y\in{\U}(\mathscr{N})$ with
$$
 x=\sum_jx_j,\qquad y=\sum_jy_j,\qquad [x,y]=\sum_j[x_j,y_j]=u.
\eqno\hbox{\qedsymbol}
$$\let\qed\relax
\end{proof}

\section{Four symmetries in type \texorpdfstring{$\mathrm{II}_1$}{II1}
algebras}\label{sec:four}

We first show that  the unit 1 of a finite von Neumann algebra can be written as a sum of finite  orthogonal  equivalent   projections. This result is well-known. For completeness, we provide a detailed proof here.

\begin{lemma}\label{lem:partition}
Let ${\A}$ be a maximal abelian von Neumann subalgebra of a type $\mathrm{II}_1$ von Neumann algebra $\mathscr{M}$. For each integer $n\ge1$, there exists an orthogonal family of projections $\{p_1, \cdots, p_n\}$ in ${\P}({\A})$ such that
$$
 1=\sum_{j=1}^n p_j, \quad p_i\sim p_j
 \quad(1\le i,j\le n).
$$
\end{lemma}

\begin{proof}
For a factor this is Kadison's diagonalization theorem \cite{KadisonDiagonal}. In general, take a maximal orthogonal family $(z_i)_i$ of supports of nonzero normal positive functionals on $Z(\mathscr{M})$; then $\sum_i z_i=1$ (in strong operator topology) by maximality. Composing a faithful normal state of $Z(\mathscr{M})z_i$ with the center-valued trace of $\M$ gives a faithful normal tracial state on $\mathscr{M}z_i$. Apply Kadison's result to ${\A}z_i\subseteq \mathscr{M}z_i$: there exist orthogonal projections $p_{ij}\in \A z_i$ such that $z_i=\sum_j p_{ij}$ with $p_{ij}\sim p_{ik}$. Then $p_j=\sum_i p_{ij}$ gives the desired partition: for fixed $j,k$, the partial isometries implementing $p_{ij}\sim p_{ik}$ have orthogonal initial and final projections, so they sum to a partial isometry implementing $p_j\sim p_k$.
\end{proof}

Since the corner algebra $p\mathscr{M}p$ in the proof of Theorem~\ref{thm:main} has nontrivial center in general, the factor level statement of Section~\ref{sec:commutators} does not suffice; the next proposition removes this restriction by disintegrating over the center.

\begin{proposition}\label{prop:central}
Let $\mathscr{M}$ be a type $\mathrm{II}_1$ von Neumann algebra. For each $u\in{\U}(\mathscr{M})$, there exist $x,y\in{\U}(\mathscr{M})$ such that $u=[x,y]$.
\end{proposition}

\begin{proof}
Suppose $\mathscr{M}$ has a faithful normal tracial state $\tau$. For each $n\ge1$, we can choose a unital system of $2^n\times2^n$ matrix units $\{e^{(n)}_{ij}\}$ in $\mathscr{M}$ using Lemma~\ref{lem:partition}. Put
$$
 \mathscr{E}_0=C^*(u,e^{(n)}_{ij}:n\ge1,\ 1\le i,j\le 2^n),\qquad \mathscr{E}=W^*(\mathscr{E}_0).
$$
For a normed space $X$, write $X_1=\{x\in X:\|x\|\le1\}$. By Kaplansky density $(\mathscr{E}_0)_1$ is $\|\cdot\|_2$-dense in $\mathscr{E}_1$. Since $\mathscr{E}_0$ is norm separable, $L^2(\mathscr{E},\tau|_{\mathscr{E}})$ is separable. The left multiplication representation on this Hilbert space is faithful and normal, so $\mathscr{E}$ has separable predual.

By direct integral decomposition of von Neumann algebras, we can write
$$
 \mathscr{E}=\int_\Omega^\oplus \mathscr{E}_\omega\,d\mu(\omega)
$$
over a standard Borel probability space $(\Omega,\mu)$, with finite factors $\mathscr{E}_\omega$ and normalized traces $\tau_\omega$ almost everywhere. Use the tracial decomposition on the Hilbert spaces $L^2(\mathscr{E}_\omega,\tau_\omega)$ \cite{GaoJekel}. The countably many matrix-unit relations hold on a common conull set; in the selection below we shall discard further null sets, each defined by countably many conditions, so that the intersection of all the discarded conull sets remains conull. For every $\omega$ in that set,
$$
 M_{2^n}(\mathbb C)\hookrightarrow \mathscr{E}_\omega\quad(n\ge1)
$$
via unital embeddings. A unital embedding of $M_k(\mathbb C)$ into $M_d(\mathbb C)$ forces $k\mid d$ (the identity of $M_d(\mathbb C)$ then splits into $d/k$ minimal projections of the image), so $M_d(\mathbb C)$ cannot contain $M_{2^n}(\mathbb C)$ when $2^n>d$; hence $\mathscr{E}_\omega$ is of type $\mathrm{II}_1$ almost everywhere.

On a Borel conull set identify the Hilbert space fibres with a fixed separable infinite-dimensional Hilbert space $K$. On the unit ball ${\B}_1$ of ${\B}(K)$, the weak operator topology is compact metrizable and the strong$^*$ topology is Polish. For an orthonormal basis $(\xi_j)_j$ of $K$,
$$
 \|a\xi\|^2=\sum_j|\langle a\xi,\xi_j\rangle|^2,\qquad
 \|a^*\xi\|^2=\sum_j|\langle a\xi_j,\xi\rangle|^2 .
$$
Thus the seminorms defining the strong$^*$ topology are weak-operator Borel. On the unit ball a countable subfamily suffices, so the two Borel structures coincide. Take the measurable sections $d_k(\omega)$ dense in the fibre unit balls for $\|\cdot\|_{2,\tau_\omega}$ from \cite{GaoJekel}. In the left multiplication representation, $\|\cdot\|_{2,\tau_\omega}$-convergence on the unit ball implies strong$^*$ convergence. Indeed, for $a,b\in \mathscr{E}_\omega$, $\|ab\|_{2,\tau_\omega}\le\|a\|_{2,\tau_\omega}\|b\|$, and $\|a^*\|_{2,\tau_\omega}=\|a\|_{2,\tau_\omega}$. After taking Borel versions and discarding a common null set, the $d_k(\omega)$ are weak-operator dense in each fibre unit ball. Let $d_{\mathrm w}$ metrize the weak operator topology on ${\B}_1$. Then $a\in(\mathscr{E}_\omega)_1$ if and only if
$$
 \inf_k d_{\mathrm w}(a,d_k(\omega))=0 .
$$
Thus $(\omega,a)\mapsto\mathbf 1_{(\mathscr{E}_\omega)_1}(a)$ is Borel. Choose a Borel representative $u(\omega)$ of $u$. On bounded sets multiplication and adjoint are strong$^*$ continuous, and unitarity is the closed condition $a^*a=aa^*=1$. Intersect the common Borel conull set for the factor and matrix-unit conditions with that on which $u(\omega)\in{\U}(\mathscr{E}_\omega)$. Denote the resulting Borel conull set by $\Omega_0$. Then
$$
 \bigl\{(\omega,x,y)\in\Omega_0\times{\B}_1^2:
       x,y\in{\U}(\mathscr{E}_\omega),\ xyx^*y^*=u(\omega)\bigr\}
$$
is Borel and has nonempty sections over $\Omega_0$ by Theorem~\ref{thm:commutator}. The Jankov--von Neumann theorem \cite{Kechris} gives a universally measurable selection $(x_\omega,y_\omega)$. For the completed measure these fields admit Borel versions, which take values in the fibre unit balls almost everywhere. They are therefore essentially bounded measurable operator fields and define unitaries in $\mathscr{E}$ by
$$
 x=\int_\Omega^\oplus x_\omega\,d\mu(\omega),\qquad
 y=\int_\Omega^\oplus y_\omega\,d\mu(\omega),\qquad [x,y]=u.
$$

For general $\mathscr{M}$, take the central projections $z_i$ constructed in the proof of Lemma~\ref{lem:partition}. Apply the tracial-state case in each $\mathscr{M}z_i$ to obtain $[x_i,y_i]=uz_i$. The von Neumann algebra direct product $\mathscr{M}=\prod_i \mathscr{M}z_i$ gives unitaries $x=(x_i)_i$ and $y=(y_i)_i$ in $\mathscr{M}$, with commutator $u$.
\end{proof}

\begin{lemma}\label{lem:four-matrix}
Let $\mathscr{B}$ be a unital von Neumann algebra and $a,b,d\in{\U}(\mathscr{B})$. For $z\in{\U}(\mathscr{B})$, set
$$
 F(z)=\begin{pmatrix}0&z\\z^*&0\end{pmatrix}.
$$
The unitary $\operatorname{diag}(a,b)$ is a product of four symmetries, each interchanging the two coordinate projections, with prescribed last factor $F(d)$, if and only if $adbd^*$ is a single unitary commutator in $\mathscr{B}$.
\end{lemma}

\begin{proof}
Conjugation by $\operatorname{diag}(1,d)$ sends $\operatorname{diag}(a,b)$ to $\operatorname{diag}(a,dbd^*)$ and $F(z)$ to $F(zd^*)$. Thus we may take $d=1$. Each symmetry exchanging the coordinate projections has zero diagonal blocks. Self-adjointness makes its off-diagonal entries adjoints, and its square is the identity exactly when the upper right entry is unitary. Thus the symmetries in question are precisely the $F(z)$. Since $F(z)F(w)=\operatorname{diag}(zw^*,z^*w)$,
$$
 F(z_1)F(z_2)F(z_3)F(1)
   =\operatorname{diag}(z_1z_2^*z_3,z_1^*z_2z_3^*).
$$
If $ab=[x,y]$, substitute $(z_1,z_2,z_3)=(y^*x^*a,x^*a,ya)$ to obtain
\begin{equation}\label{eq:four-matrix}
 \operatorname{diag}(a,b)
 =F(y^*x^*a)F(x^*a)F(ya)F(1).
\end{equation}
Conversely, write $\operatorname{diag}(a,b)=F(z_1)F(z_2)F(z_3)F(1)$. Then $a=z_1z_2^*z_3$ and $b=z_1^*z_2z_3^*$. Set $x=z_2^*z_3$ and $y=z_1^*z_2$. Then $a=z_1x$ and $b=yx^*y^*z_1^*$. Indeed, $x^*y^*z_1^*=z_3^*z_2z_2^*z_1z_1^*=z_3^*$. Consequently
$$
 ab=z_1xyx^*y^*z_1^*=[z_1xz_1^*,z_1yz_1^*].
\eqno\hbox{\qedsymbol}
$$\let\qed\relax
\end{proof}

Now we are in a position to give the proof of our main result.

\begin{proof}[Proof of Theorem~\ref{thm:main}]
The proof has three steps: choose a reducing projection $p$ with $T_{\mathscr{M}}(p)=\tfrac12 1$; identify $\mathscr{M}$ with $M_2(p\mathscr{M}p)$ through a partial isometry exchanging $p$ and $1-p$; and apply Proposition~\ref{prop:central} and Lemma~\ref{lem:four-matrix} in that corner. A projection $p$ with $pu=up$ and $T_{\mathscr{M}}(p)=\tfrac12 1$ exists by Lemma~\ref{lem:partition}, applied to a maximal abelian von Neumann subalgebra containing $u$. Now fix any such projection $p$. Write $q=1-p$. Since $T_{\mathscr{M}}(p)=T_{\mathscr{M}}(q)$, choose $w\in \mathscr{M}$ with $w^*w=p$, $ww^*=q$. Put $\mathscr{B}=p\mathscr{M}p$. Since $T_{\mathscr{M}}(p)=\tfrac12 1$, the central support of $p$ is $1$, and its corner is of type $\mathrm{II}_1$. The isomorphism
$$
 X\longmapsto
 \begin{pmatrix}pXp&pXw\\w^*Xp&w^*Xw\end{pmatrix}
$$
from $\mathscr{M}$ to $M_2(\mathscr{B})$ sends
$$
 p\mapsto\operatorname{diag}(p,0),\qquad
 w+w^*\mapsto F(p),\qquad
 u\mapsto\operatorname{diag}(a,b),\quad a=up,\quad b=w^*uw.
$$
Here $F(p)$ denotes $F(1_{\mathscr{B}})$ under $1_{\mathscr{B}}=p$, so a symmetry interchanging $p$ and $q$ exists. Let $F(d)$ represent the prescribed last factor $s_4$. Proposition~\ref{prop:central} gives $adbd^*=[x,y]$ in $\mathscr{B}$. Lemma~\ref{lem:four-matrix} gives the required factorization. For each factor $s$,
$$
 (p-q)s(p-q)=-s
 \quad\Longrightarrow\quad
 T_{\mathscr{M}}(s)=T_{\mathscr{M}}((p-q)s(p-q))=-T_{\mathscr{M}}(s).
$$

Thus $T_{\mathscr{M}}(s)=0$. The strict inclusion follows from the non-density of ${\S}(\mathscr{M})^3$ in ${\U}(\mathscr{M})$ proved in \cite{BNS}, {  which was originally proved by Radjavi in 1969 (see \cite{Ra})}.
\end{proof}

\begin{remark}
Theorem~\ref{thm:main} applies to the hyperfinite $\mathrm{II}_1$ factor $\R$ and to type $\mathrm{II}_1$ algebras $\M$ satisfying  $\mathscr{M}\cong M_2(\mathscr{M})$. When $\mathscr{M}$ is a factor, all four symmetries have trace zero for its normalized trace (i.e., balanced symmetries).
\end{remark}

\begin{corollary}\label{cor:general-four}
Let $\mathscr{M}$ be a von Neumann algebra. Write $M_n(Z_n)$ for its finite homogeneous type I summands, with abelian centers $Z_n$ and center-valued determinants $\det_{Z_n}$. For $u\in{\U}(\mathscr{M})$, let $u_n$ be its component in $M_n(Z_n)$. Then
$$
 u\in{\S}(\mathscr{M})^4
 \quad\Longleftrightarrow\quad
 ({\det}_{Z_n}u_n)^2=1_{Z_n}
 \quad\text{for every nonzero summand }M_n(Z_n).
$$
\end{corollary}

\begin{proof}
Necessity follows by restricting the four factors to each finite homogeneous summand and using multiplicativity of $\det_{Z_n}$. For sufficiency, use the homogeneous type I criterion of \cite[Theorem 2.4]{BNS}, Theorem~\ref{thm:main} on the type $\mathrm{II}_1$ summand, and Fillmore's {corollary \cite{Fillmore}} on the properly infinite summand. The central direct sums of the four families of factors are symmetries with product $u$.
\end{proof}

\section{Two symmetries, Haar unitaries, and relative commutants}\label{sec:haar}

Let $m$ be normalized Haar measure on $\mathbb T$. For a faithful normal tracial state $\tau$, uniqueness of Fourier coefficients gives
$$
 u\text{ is Haar with respect to }\tau
 \quad\Longleftrightarrow\quad
 \int_{\mathbb T}z^n\,d\mu_u(z)=\int_{\mathbb T}z^n\,dm(z)
 \quad(n\in\mathbb Z)
 \quad\Longleftrightarrow\quad \mu_u=m .
$$

This section has two goals. First, we characterize the norm closure of ${\S}(\mathscr{M})^2$ in a finite von Neumann algebra (Theorem~\ref{thm:two-closure}); for Haar unitaries the approximation is explicit and quantitative (Corollary~\ref{cor:haar-approx}), and the last symmetry in Theorem~\ref{thm:main} can be realized explicitly as a corner symmetry (Proposition~\ref{prop:haar-corners}). Second, we determine when the four symmetries of Theorem~\ref{thm:main} can be chosen to commute with $u$ (Theorem~\ref{prop:relative}) and give the corresponding quantitative obstruction (Proposition~\ref{prop:noncommuting}).

\subsection{Norm closure of two-symmetry products}

For a Borel set $D\subseteq\mathbb T$ put $D^\#=\{\overline z:z\in D\}$. Thus $1_D(u^*)=1_{D^\#}(u)$ for $u\in{\U}(\mathscr{M})$. For a unitary $u$ we call the map $D\mapsto T_{\mathscr{M}}(1_D(u))$, defined on Borel subsets of $\mathbb T$, the center-valued spectral distribution of $u$.

\begin{samepage}
\begin{theorem}\label{thm:two-closure}
Let $\mathscr{M}$ be a finite von Neumann algebra with normalized center-valued trace $T_{\mathscr{M}}$, and let $u\in{\U}(\mathscr{M})$. The following are equivalent.
\begin{enumerate}[label=\textup{(\arabic*)},leftmargin=*]
\item $u\in\overline{{\S}(\mathscr{M})^2}^{\,\|\cdot\|}$.
\item There are $w_n\in{\U}(\mathscr{M})$ with $\|w_nuw_n^*-u^*\|\to0$.
\item $T_{\mathscr{M}}(1_D(u))=T_{\mathscr{M}}(1_{D^\#}(u))$ for every Borel set $D\subseteq\mathbb T$.
\end{enumerate}
In a finite factor, the last condition means that the trace spectral distribution is invariant under conjugation on $\mathbb T$. Under these conditions, the approximants in (1) may have the same center-valued spectral distribution as $u$.
\end{theorem}
\end{samepage}

\begin{proof}
If $u_n=s_nt_n\to u$ in norm with $s_n,t_n$ symmetries, then
$$
 s_nu_ns_n=u_n^*,\qquad \|s_nus_n-u^*\|\le2\|u-u_n\|.
$$
This proves that (1) implies (2). Sherman's theorem \cite[Theorem 1.3]{Sherman} describes the norm closure of the unitary orbit of a normal operator in a finite von Neumann algebra: it consists of the normal operators whose crude $M$-multiplicity function agrees with that of the given operator, and for a unitary this function records exactly the center-valued spectral distribution $D\mapsto T_{\mathscr{M}}(1_D(u))$, atoms included. Thus (2) is equivalent to $1_G(u)\sim1_{G^\#}(u)$ for every relatively open $G\subseteq\mathbb T$, which is (3) on open sets. Applying normal positive functionals on $Z(\mathscr{M})$ extends this equality to all Borel sets by regularity of the finite center-valued measures and uniqueness of finite Borel measures. Thus (2) and (3) are equivalent.

Suppose (3) holds. Partition the open upper semicircle into finitely many Borel arcs $D_j$ of diameter at most $\delta>0$. The conjugate arcs partition the open lower semicircle. For each $j$, choose $\lambda_j\in D_j$; since the diameter of $D_j$ is at most $\delta$, the values of $u$ on $D_j$ stay within $\delta$ of $\lambda_j$. Let $p_j=1_{D_j}(u)$, $q_j=1_{D_j^\#}(u)$. By (3) these two projections have equal center-valued trace, so choose $w_j$ with $w_j^*w_j=p_j$ and $w_jw_j^*=q_j$. Put $e_\pm=1_{\{\pm1\}}(u)$ (either of which may vanish) and set
$$
 s=e_++e_-+\sum_j(w_j+w_j^*),\qquad
 u_\delta=e_+-e_-+\sum_j\bigl(up_j+w_j u^*p_jw_j^*\bigr).
$$
The summands of $u_\delta$ are unitaries in their respective corners. Orthogonality gives $s=s^*$ and $s^2=e_++e_-+\sum_j(p_j+q_j)=1$. Multiplying on each pair $p_j,q_j$ gives
$$
 s(up_j)s=w_jup_jw_j^*,\qquad
 s(w_j u^*p_jw_j^*)s=u^*p_j.
$$
On $e_\pm$, $s$ fixes $\pm e_\pm$ under conjugation. Thus
$$
 su_\delta s=u_\delta^*,\qquad (su_\delta)^*=u_\delta^*s=su_\delta,\qquad
 u_\delta=s(su_\delta)\in{\S}(\mathscr{M})^2.
$$
The difference $u_\delta-u$ is supported on $\sum_jq_j$, and
$$
 \|(u_\delta-u)q_j\|
 \le\|w_ju^*p_jw_j^*-\overline\lambda_jq_j\|
    +\|uq_j-\overline\lambda_jq_j\|\le2\delta.
$$
Since the $q_j$ reduce $u_\delta-u$, the maximum of these bounds gives $\|u_\delta-u\|\le2\delta$. For each Borel set $D$, condition (3) gives
\begin{align*}
 T_{\mathscr{M}}(1_D(u_\delta)q_j)
 &=T_{\mathscr{M}}(w_j1_{D^\#\cap D_j}(u)w_j^*)\\
 &=T_{\mathscr{M}}(1_{D^\#\cap D_j}(u))
 =T_{\mathscr{M}}(1_{D\cap D_j^\#}(u)).
\end{align*}
The spectral projections agree on the other summands.
\end{proof}

\begin{corollary}\label{cor:two-topologies}
In a faithful normal representation of a finite von Neumann algebra $\mathscr{M}$, the strong and norm closures of ${\S}(\mathscr{M})^2$ coincide. If $\mathscr{M}$ has a faithful normal tracial state $\tau$, they also coincide with the $\|\cdot\|_2$-closure relative to $\mathscr{M}$.
\end{corollary}

\begin{proof}
Let $u$ be the strong limit of a net $(u_\alpha)$ in ${\S}(\mathscr{M})^2$. Then $u\in \mathscr{M}$ is an isometry, hence unitary by finiteness. For every vector $\xi$,
$$
 \|(u_\alpha^*-u^*)\xi\|=\|\xi-u_\alpha u^*\xi\|\longrightarrow0.
$$
Approximating continuous $f:\mathbb T\to\mathbb C$ by Laurent polynomials yields strong convergence of $f(u_\alpha)$ to $f(u)$ and of $f(u_\alpha^*)$ to $f(u^*)$. For a normal positive functional $\varphi$ on $Z(\mathscr{M})$, bounded strong convergence and normality give
$$
 \varphi T_{\mathscr{M}}(f(u))
 =\lim_\alpha\varphi T_{\mathscr{M}}(f(u_\alpha))
 =\lim_\alpha\varphi T_{\mathscr{M}}(f(u_\alpha^*))
 =\varphi T_{\mathscr{M}}(f(u^*)).
$$
Uniqueness of finite Borel measures gives condition (3) of Theorem~\ref{thm:two-closure}. Its conclusion places $u$ in the norm closure. For the $\|\cdot\|_2$-closure in $\mathscr{M}$, use the trace representation, in which $\|\cdot\|_2$-convergence on bounded sets implies strong convergence. Norm convergence implies convergence in both topologies.
\end{proof}

\begin{remark} When $\M$ is a type $\mathrm{II}_1$ factor, both factors of each approximation can be chosen to have zero center-valued trace. By Lemma~\ref{lem:partition}, each nonzero real spectral corner has a symmetry obtained by halving its identity into equivalent projections. Use this symmetry in place of $e_\pm$ in $s$. On those corners $u_\delta$ equals $\pm e_\pm$, so both $s$ and $su_\delta$ have zero center-valued trace there. On each paired arc the factors have zero diagonal blocks and hence zero center-valued trace.
\end{remark}

The following example shows that the factor assumption cannot be dropped.

\begin{example}\label{ex:center-haar}
Let $\R$ be the hyperfinite type $\mathrm{II}_1$ factor and let
$$
\M=\R\oplus \R,\qquad \tau=\tfrac12(\tau_{\R}\oplus\tau_{\R}).
$$
Choose $h=h^*\in \R$ with uniform spectral distribution on $[0,\pi]$ for $\tau_{\R}$. Such an $h$ can be constructed in a diffuse abelian subalgebra by successive halvings. For $u=e^{ih}\oplus e^{-ih}$, the two scalar spectral distributions are the normalized arc measures on the upper and lower semicircles. Hence $\mu_u=m$, the normalized Haar measure on $\mathbb T$. For $D=\{z\in\mathbb T:\operatorname{Im}z>0\}$,
$$
 T_{\mathscr{M}}(1_D(u))=1\oplus0,\qquad T_{\mathscr{M}}(1_{D^\#}(u))=0\oplus1 .
$$
Theorem~\ref{thm:two-closure} gives $u\notin\overline{{\S}(\mathscr{M})^2}^{\,\|\cdot\|}$.
\end{example}

\subsection{Haar approximation and corner products}

\begin{corollary}\label{cor:haar-approx}
Every Haar unitary $u$ in a type $\mathrm{II}_1$ factor $\mathscr{M}$ lies in $\overline{{\S}(\mathscr{M})^2}^{\,\|\cdot\|}$. For each positive integer $\ell$, there is $u_\ell\in{\S}(\mathscr{M})^2$ satisfying
$$
 \|u-u_\ell\|\le 2\sin\bigl(\pi/(4\ell)\bigr).
$$
The approximant $u_\ell$ can be chosen with finite spectrum and both symmetry factors of trace zero.
\end{corollary}

\begin{proof}
Let $D_j$ be the arc with arguments in $[j\pi/\ell,(j+1)\pi/\ell)$ for $0\le j<2\ell$. The projections $p_j=1_{D_j}(u)$ have trace $1/(2\ell)$, and endpoints have zero spectral projection. Put $\lambda_j=e^{i(2j+1)\pi/(2\ell)}$ and $u_\ell=\sum_j\lambda_jp_j$. The paired indices $j,2\ell-1-j$ have conjugate midpoints. Match $p_j$ to $p_{2\ell-1-j}$ by a partial isometry $w_j$ for $0\le j<\ell$. Then $s=\sum_{j=0}^{\ell-1}(w_j+w_j^*)$ satisfies $su_\ell s=u_\ell^*$. With $p=\sum_{j=0}^{\ell-1}p_j$, both $s$ and $su_\ell$ interchange $p$ and $1-p$, so their traces vanish. The spectral theorem gives
$$
 \|u-u_\ell\|
 \le \max_{0\le j<2\ell}\sup_{z\in D_j}|z-\lambda_j|
 =2\sin\bigl(\pi/(4\ell)\bigr).
\eqno\hbox{\qedsymbol}
$$\let\qed\relax
\end{proof}

\begin{proposition}\label{prop:haar-corners}
Let $u$ be Haar in a type $\mathrm{II}_1$ factor $(\mathscr{M},\tau)$, and let $H=\operatorname{Arg}(u)$ be the self-adjoint argument with values in $(-\pi,\pi]$. Set $p=1_{(0,\pi]}(H)$ and $q=1-p$. For every integer $\ell>\pi$, there is a partial isometry $w$ with $w^*w=p$ and $ww^*=q$ such that, for $a=up$ and $b=w^*uw$,
$$
 \|ab-p\|\le\pi/\ell,\qquad \tau_p(\operatorname{Log}(ab))=0 .
$$
Here the logarithm is principal in $p\mathscr{M}p$. For $s=w+w^*$, the unitary $v_\ell=a+wa^*w^*$ is a Haar unitary, $\|u-v_\ell\|\le\pi/\ell$, and $v_\ell=(v_\ell s)s$ is a product of two trace-zero symmetries. The unitary $u$ admits a factorization into four symmetries with the same last factor $s$.
\end{proposition}

\begin{proof}
Partition $(0,\pi]$ into $\ell$ intervals $I_j$ of length $\pi/\ell$ with midpoints $m_j$. For $p_j=1_{I_j}(H)$ and $q_j=1_{-I_j}(H)$, the Haar distribution gives $\tau(p_j)=\tau(q_j)=1/(2\ell)$. Since the endpoint projections vanish, $\sum_jp_j=p$ and $\sum_jq_j=q$. Choose partial isometries $w_j$ and set
$$
 \begin{gathered}
 w_j^*w_j=p_j,\quad w_jw_j^*=q_j,\qquad
 w=\sum_j w_j,\quad w^*w=p,\quad ww^*=q,\\
 h=Hp,\qquad k=w^*Hw,\qquad d=h+k.
 \end{gathered}
$$
Functional calculus gives
$$
 \|(h-m_jp)p_j\|,\ \|(k+m_jp)p_j\|\le\frac{\pi}{2\ell},
 \qquad \|d\|\le\frac{\pi}{\ell}.
$$
The normalized corner traces are $\tau_p(h)=\pi/2$ and $\tau_p(k)=-\pi/2$, so $\tau_p(d)=0$.

In $p\mathscr{M}p$, with identity $p$, set $A_t=-h+td$ and $c_t=e^{ih}e^{iA_t}$ for $0\le t\le1$. The standard Duhamel derivative formula
$$
 \frac{d}{dt}e^{iA_t}
 =i\int_0^1 e^{i(1-r)A_t}d\,e^{irA_t}\,dr
$$
gives $\|c_t-p\|\le t\|d\|\le t\pi/\ell<1$, since $c_0=p$. Using the trace identity for the principal logarithm as in Lemma~\ref{lem:blocks} and cyclicity inside the integral, we obtain
$$
 \frac{d}{dt}\tau_p(\operatorname{Log} c_t)
 =\tau_p(c_t'c_t^*)=i\tau_p(d)=0 .
$$
Now $c_1=ab$ and $\operatorname{Log} c_0=0$.

For a Borel set $D\subseteq\mathbb T$, the spectral distribution of $v_\ell=up+wu^*pw^*$ is
$$
 \tau(1_D(v_\ell))
 =\tau(1_D(u)p)+\tau(1_{D^\#}(u)p)
 =\tau(1_D(u)).
$$
The last equality uses Haar measure and the conjugate upper and lower semicircles. For $s=w+w^*$, we have
$$
 sv_\ell s=v_\ell^*,\qquad v_\ell=(v_\ell s)s,\qquad
 \|u-v_\ell\|=\|b-a^*\|=\|ab-p\|.
$$
Both factors interchange $p$ and $q$ and have trace zero. Apply Theorem~\ref{thm:main} to $u$ with last factor $s$.
\end{proof}

\begin{example}\label{ex:rotation}
The closure in Corollary~\ref{cor:haar-approx} is necessary, even in the hyperfinite factor. Let $\omega\in\mathbb T$ have infinite order. Consider the group measure-space algebra of an irrational rotation,
$$
 \mathscr{M}=L^\infty(\mathbb T,m)\rtimes\mathbb Z ,
$$
with implementing unitary $V$ chosen so that $VuV^*=\omega u$, where $u(z)=z$. The rotation is free and ergodic. Its amenable orbit equivalence relation is hyperfinite by \cite{ConnesFeldmanWeiss}, so $ \mathscr{M}$ is the hyperfinite type $\mathrm{II}_1$ factor. The coordinate unitary $u$ is Haar. If $xu=u^*x$ for $x\in \mathscr{M}$, write its $L^2$ Fourier series as $\sum_n f_nV^n$. Equality of the coefficients gives
$$
 (\omega^n z-\overline z) f_n(z)=0
 \quad\text{for almost all }z\in\mathbb T .
$$
For each $n$ the zero set of $\omega^nz-\overline z$ is finite and Haar-null. Thus all $f_n$ vanish, so $x=0$. If $u=st$ for symmetries $s,t$, then $su=u^*s$ gives a nonzero intertwiner. Hence $u\notin{\S}(\mathscr{M})^2$.
\end{example}

\subsection{Factorizations in the relative commutant}

Theorem~\ref{thm:main} gives factorizations in $\mathscr{M}$, and for Haar unitaries Proposition~\ref{prop:haar-corners} realizes the last factor as an explicit symmetry $s=w+w^*$ interchanging the spectral halves of $u$. Requiring every factor to commute with $u$ imposes a restriction on the type of the relative commutant $\{u\}'\cap \mathscr{M}$.

\begin{theorem}\label{prop:relative}
Let $u$ be a Haar unitary in a type $\mathrm{II}_1$ factor $\mathscr{M}$ and set $\mathscr{N}=\{u\}'\cap \mathscr{M}$. Then $u\in{\S}(\mathscr{N})^4$ if and only if $\mathscr{N}$ has no nonzero type I direct summand. If $\mathscr{N}$ has a nonzero type I direct summand, no finite product of symmetries in $\mathscr{N}$ equals $u$.
\end{theorem}

\begin{proof}
If $\mathscr{N}$ has no type I summand, then $\N$  is of type $\mathrm{II}_1$ and the result follows from  Theorem~\ref{thm:main}.
Otherwise there is a nonzero central projection $e\in \mathscr{N}$ such that $\mathscr{N} e\cong M_n(\mathscr{Z})$ for some abelian von Neumann algebra $\mathscr{Z}$ and $n\ge1$. Since $ue\in Z(\mathscr{N} e)$, $\det_{\mathscr{Z}}(ue)=(ue)^n$ under the identification of the centers (the determinant of a scalar matrix $f\in\mathscr{Z}$ acting on $\mathscr{Z}^n$ equals $f^n$). Each symmetry in $\mathscr{N} e$ has determinant with square $1_{\mathscr{Z}}$. If $u$ is a finite product of symmetries in $\mathscr{N}$, then $ue$ is such a product in $\mathscr{N} e$ and therefore
$$
 ({\det}_{\mathscr{Z}}(ue))^2=1_{\mathscr{Z}}
 \quad\Longrightarrow\quad
 u^{2n}e=e
 \quad\Longrightarrow\quad
 e\le1_{\{z\in\mathbb T:z^{2n}=1\}}(u)=0.
$$
The last equality follows because the Haar spectral distribution is atomless. This contradicts $e\ne0$.
\end{proof}

\begin{remark}
If $W^*(u)$ is a maximal abelian von Neumann subalgebra  in a type $\mathrm{II}_1$ factor $\mathscr{M}$, then $\{u\}'\cap \mathscr{M}=W^*(u)$. Thus any factorization of the Haar unitary $u$ into symmetries contains a factor outside $W^*(u)$ by Theorem~\ref{prop:relative}.
\end{remark}

\begin{proposition}\label{prop:noncommuting}
Let $u$ be Haar in a type $\mathrm{II}_1$ factor $\mathscr{M}$ and  $\A\subseteq \mathscr{M}$  a unital abelian von Neumann subalgebra containing $u$. Let $E_{\A}$ be the trace-preserving conditional expectation from $\M$ onto $\A$. If $u=s_1\cdots s_k$ for symmetries $s_j\in \mathscr{M}$, then
$$
 \sum_{j=1}^k\|s_j-E_{\A}(s_j)\|_2\ge \frac1{\sqrt2}.
$$
 Suppose $\A=W^*(u)$ is maximal abelian and $s_{j,n}\in{\S}(\mathscr{M})$ satisfy $u_n=s_{1,n}\cdots s_{k,n}\to u$ in $L^2$ and $s_{j,n}u_n=u_ns_{j,n}$ for all $j,n$. Then the $k$ sequences $(s_{j,n})_n$ cannot all converge in $L^2$.
\end{proposition}

\begin{proof}
Put $a_j=E_{\A}(s_j)$. These are commuting self-adjoint contractions, so $a=a_1\cdots a_k$ is self-adjoint. Telescoping gives $\|u-a\|_2\le\sum_j\|s_j-a_j\|_2$. Since $\tau(u^2)=0$,
$$
 \|\operatorname{Im}u\|_2^2
 =\tau\bigl((2-u^2-u^{*2})/4\bigr)=\tfrac12 .
$$
Taking imaginary parts gives the first inequality. For the second assertion, suppose each $s_{j,n}$ converges in $L^2$ to $s_j$. As in Theorem~\ref{prop:fixed-commutator}, ultraweak compactness of $\mathscr{M}_1$ gives a cluster point in $\mathscr{M}_1$, and the pairings $\tau(a^*\,\cdot)$ for $a\in \mathscr{M}$ identify it with $s_j$. Thus $s_j\in \mathscr{M}_1$. The $L^2$ continuity of adjoints and products on bounded sets gives $s_j^*=s_j$, $s_j^2=1$, and $u=s_1\cdots s_k$. Also,
$$
 \|s_ju-us_j\|_2\le 2\|s_j-s_{j,n}\|_2
                     +2\|u-u_n\|_2 ,
$$
so each $s_j$ belongs to $\A$. Their product would be a symmetry, contrary to $\tau(u^2)=0$.
\end{proof}

\begin{example}\label{ex:singular}
We construct a Haar unitary that generates a singular maximal abelian subalgebra and is explicitly a product of four symmetries. Let
$$
 G=\mathbb Z_2*\mathbb Z_2*\mathbb Z_2*\mathbb Z_2
$$
with generators $a,b,c,d$ of order two. Put $g=abcd$, $H=\langle g\rangle$, $\mathscr{M}=L(G)$, and $u=\lambda(g)$, where $\lambda(h)\delta_k=\delta_{hk}$ is the left regular representation on $\ell^2(G)$ and $L(G)=\{\lambda(h):h\in G\}''$.
Thus $L(G)$ is a type $\mathrm{II}_1$ factor, with normalized trace $x\mapsto\langle x\delta_1,\delta_1\rangle$.
$u$ is a  Haar unitary in $\M$ and
$$
 u=\lambda(a)\lambda(b)\lambda(c)\lambda(d).
$$
Let $\A=L(H)$.
It is known that $A$ is a singular maximal abelian von Neumann subalgebra of $\M$. The four displayed symmetries lie outside $\A$. A symmetry $s$ with $sus=u^*$ would normalize $A$, hence belong to $\A$ and give $u=u^*$. This is a contradiction since $u$ is a Haar unitary.
\end{example}

\noindent\textbf{Funding.} L. Wang and Z. Wang are partially supported by the National Natural Science Foundation of China (12471124) and the Natural Science Foundation of Shandong Province, China (ZR2025MS93). Y. Zhang is partially supported by the National Natural Science Foundation of China (12471123). \\

\noindent\textbf{Author contributions.} All authors performed the research and wrote the first draft of the manuscript. All authors read and approved the final manuscript.\\

\noindent\textbf{Data availability.} This article has no associated data.\\

\noindent\textbf{Competing interests.} The authors declare that they have no conflict of interest.\\

\noindent\textbf{Declaration of AI Assistance.} The authors used ChatGPT (OpenAI) to discuss and develop mathematical arguments and improve the writing. We carefully reviewed every suggestion given by AI and independently checked the mathematical content. Authors take full responsibility for the final manuscript.\\

\end{document}